\documentclass[a4paper, 11pt]{article}
\usepackage[utf8]{inputenc}
\usepackage[T1]{fontenc}

\usepackage[
	sorting = nyt,
	backend = biber,
	hyperref = auto,
	backref = true,
	doi = false,
	url = false
]{biblatex}

\usepackage{mathtools}	% loads amsmath; amsthm must be loaded after amsmath
\usepackage{amsthm}
\usepackage{amssymb}
\usepackage{stmaryrd}	\SetSymbolFont{stmry}{bold}{U}{stmry}{m}{n}	% To avoid warnings
\usepackage{bm}
\usepackage{nccrules}
\usepackage{mathrsfs}
\usepackage{euscript}
\usepackage{upgreek}
\usepackage{tikz-cd}
\usetikzlibrary{positioning, shapes.geometric, patterns, graphs, decorations.pathmorphing}

\usepackage{paralist}
\usepackage{microtype}

\PassOptionsToPackage{hyphens,spaces}{url}  % Better URL handling
\usepackage[colorlinks]{hyperref}
\hypersetup{
	linkcolor=blue,
	citecolor=red,
	urlcolor=teal,
	pdftitle = {On the inductivity of Archimedean \texorpdfstring{$\gamma$}{γ}-factors},
	pdfauthor = {Wen-Wei Li}
}

\newcommand{\Z}{\ensuremath{\mathbb{Z}}}

\newcommand{\R}{\ensuremath{\mathbb{R}}}
\newcommand{\CC}{\ensuremath{\mathbb{C}}}

\newcommand{\Ind}{\operatorname{Ind}}

\newcommand{\sgn}{\operatorname{sgn}}	% \operatorname form, as in ArthurMp: keeps the spacing of \sgn(x) and \sgn \oplus

\newcommand{\identity}{\ensuremath{\mathrm{id}}}

\newcommand{\rightiso}{\ensuremath{\stackrel{\sim}{\rightarrow}}}

\newcommand{\Ad}{\operatorname{Ad}}

\newcommand{\Gm}{\ensuremath{\mathbb{G}_\mathrm{m}}}

\newcommand{\GL}{\operatorname{GL}}
\newcommand{\PGL}{\operatorname{PGL}}

\newcommand{\SL}{\operatorname{SL}}

\newcommand{\Lgrp}[1]{\ensuremath{{}^{\mathrm{L}} #1}}	% The L-group

\newcommand{\bpsi}{\ensuremath{\uppsi}}			% additive character
\newcommand{\WR}{W_{\R}}					% Weil group of R
\newcommand{\GalR}{\mathrm{Gal}_{\R}}				% Gal(\CC/\R)
\newcommand{\blocksim}{\mathbin{\sim_{\mathrm B}}}	% block equivalence

\newcommand{\Oinf}{\mathfrak O_{\R}}
\newcommand{\Eig}{\operatorname{Eig}}
\newcommand{\Lift}{\operatorname{Lift}}

\theoremstyle{plain}
\newtheorem{proposition}{Proposition}
\newtheorem{lemma}[proposition]{Lemma}
\newtheorem{theorem}[proposition]{Theorem}
\newtheorem{corollary}[proposition]{Corollary}
\theoremstyle{definition}
\newtheorem{definition}[proposition]{Definition}
\newtheorem{definition-theorem}[proposition]{Definition--Theorem}
\newtheorem{definition-proposition}[proposition]{Definition--Proposition}
\newtheorem{remark}[proposition]{Remark}

\numberwithin{equation}{section}
\numberwithin{proposition}{section}

\usepackage[nottoc]{tocbibind}

\usepackage{geometry}
\usepackage{lmodern}

\title{On the inductivity of Archimedean $\gamma$-factors}
\author{Wen-Wei Li}
\date{}

\DeclareFieldFormat{postnote}{#1}	% Disable pagination in postnote for biblatex
\makeatletter
\renewcommand{\l@section}{\@dottedtocline{1}{1.5em}{2.0em}}
\renewcommand{\l@subsection}{\@dottedtocline{2}{4.0em}{3.0em}}
\makeatother

\begin{document}
\maketitle

\begin{abstract}
	For a real reductive group, we prove the inductivity (or multiplicativity) of Artin $\gamma$-factors for all irreducible constituents in parabolically induced representations, and all finite-dimensional algebraic representations of the L-group. Moreover, we show that the Artin L-function of the inducing data divides that of each such constituent. The proof is based on Vogan's infinitesimal character, a refinement of the classical one, analyzed through the geometric framework of Adams--Barbasch--Vogan. This improves some of Andler's results based on a similar approach.
\end{abstract}


\setcounter{tocdepth}{1}
\tableofcontents

\section{Introduction}\label{sec:intro}
\subsection{Background}\label{subsec:background}
Throughout, we fix a nontrivial unitary additive character $\bpsi: \R \to \CC^\times$. The goal of this article is to settle the \emph{inductivity} of real $\gamma$-factors, also known as \emph{multiplicativity}. To state it, consider
\begin{itemize}
	\item a connected reductive $\R$-group $G$,
	\item a parabolic subgroup $P$ with Levi decomposition $P = MU$, where $U$ is its unipotent radical, 
	\item a finite-dimensional algebraic representation $\rho: \Lgrp{G} \to \GL(N,\CC)$ of the L-group $\Lgrp{G} := G^\vee \rtimes \GalR$,
	\item an irreducible admissible representation $\sigma$ of $M(\R)$, with normalized parabolic induction $I^{G(\R)}_{P(\R)}(\sigma)$ to $G(\R)$.
\end{itemize}
Denote by $\iota_P$ the L-homomorphism $\Lgrp{M} \to \Lgrp{G}$ arising from $P \subset G$; only its $G^\vee$-conjugacy class matters. The inductivity of $\gamma$-factors in its strongest form, which we establish in this article, is the following assertion.

\begin{theorem}[= Corollary \ref{cor:parabolic-induction-gamma}]
	In the scenario above, for every irreducible constituent $\pi$ of $I^{G(\R)}_{P(\R)}(\sigma)$ we have
	\[ \gamma(s, \pi, \rho, \bpsi) = \gamma(s, \sigma, \rho\iota_P, \bpsi). \]
	The $\gamma$-factors above are defined through the L-parameters, i.e.\ they are Artin $\gamma$-factors.
\end{theorem}

To prove such an equality in general, the immediate obstacle is that all irreducible constituents of $I^{G(\R)}_{P(\R)}(\sigma)$ share the same classical Harish-Chandra infinitesimal character, whereas their L-parameters may vary. For $p$-adic groups, the infinitesimal character (or cuspidal support) determines any reasonably defined $\gamma$-factor and can be encoded by semisimplified L-parameters, which behave well under functorial lifts. Over the reals, however, the classical infinitesimal character does not determine Artin $\gamma$-factors: Section \ref{sec:gamma-infinitesimal-character} exhibits two irreducible representations of $\SL(3, \R)$ with the same classical infinitesimal character and the same central character (trivial), whose adjoint $\gamma$-factors differ.

The required refinement turns out to be Vogan's infinitesimal character $\Oinf(\phi)$, a pair of conjugacy classes attached to an L-parameter $\phi$; it is related to parabolic induction and composition factors through the geometric theory of Adams--Barbasch--Vogan \cite{ABV92} and Vogan's results in \cite{Vo93, Vo82, Vo81}. The value of $\pi \mapsto \Oinf(\phi_\pi)$ is constant over every block (Definition \ref{def:block-equivalence}) of irreducible admissible representations of $G(\R)$, where $\phi_\pi$ stands for the L-parameter of $\pi$.

Such a geometric approach towards inductivity has been adopted by M.\ Andler \cite{An94}, who introduced the L-Bruhat relation on L-parameters, proved that it is preserved by functorial lifting to a quasisplit group, deduced divisibility of L-functions, and compared $\gamma$-factors up to an invertible entire function for parameters related in this way. In contrast, we obtain exact $\gamma$-factor identities on the fibers of $\Oinf$ and for every constituent of a parabolic induction; this improves some of his results.

Before stating the main results and the layout of this article, let us set up the conventions.

\subsection{Conventions}
Throughout this article, $G$ will denote a connected reductive $\R$-group. Parabolic subgroups of $G$ will be written as $P = MU$, where $M$ is a Levi factor and $U$ is the unipotent radical; all these subgroups are assumed to be defined over $\R$.

The center of $G$ is denoted by $Z_G$, and similarly for centralizers. The adjoint action of groups is always denoted by $\Ad$.

Let $G(\R)$ be the real Lie group of $\R$-points of $G$. Admissible representations of $G(\R)$ are understood in terms of Harish-Chandra modules. We denote by $\Pi(G(\R))$ the set of equivalence classes of irreducible admissible representations of $G(\R)$. The functor of parabolic induction $I^{G(\R)}_{P(\R)}(\cdot)$ of representations from $M(\R)$ to $G(\R)$ will always be normalized.

For every $\pi \in \Pi(G(\R))$, let $I(\pi)$ denote the standard module whose Langlands quotient is $\pi$.

Denote by $\Lgrp{G} := G^\vee \rtimes \GalR$ the L-group of $G$, where $\GalR$ is the Galois group of $\R$, and put $\mathfrak{g}^\vee := \mathrm{Lie}(G^\vee)$; we write $\iota_P: \Lgrp{M} \to \Lgrp{G}$ for the associated L-homomorphism (see \cite[\S 3.4]{Bo79}), taken up to $G^\vee$-conjugacy. Denote by $\WR = \langle \CC^\times, j \rangle$ the Weil group of $\R$, with $jzj^{-1} = \bar z$ and $j^2 = -1$. By the Archimedean local Langlands correspondence in \cite[Theorem 1.18]{ABV92}, to each irreducible admissible representation $\pi$ of $G(\R)$ is attached an L-parameter $\phi = \phi_\pi: \WR \to \Lgrp{G}$, whose $G^\vee$-conjugacy class $[\phi]$ is uniquely determined. Thus $\Pi(G(\R))$ is partitioned into \emph{L-packets} $\Pi_\phi$ indexed by $[\phi]$.

As a special case for $G = \Gm$, the character $x\mapsto|x|^a\sgn(x)^{\epsilon}$ of $\R^\times$ has the L-parameter $\chi_{a,\epsilon}: \WR \to \CC^{\times}$ that maps $z$ to $(z\bar{z})^a$ and $j$ to $(-1)^{\epsilon}$.

\subsection{Main results}
Vogan's infinitesimal character $\Oinf(\phi) = (Y_\phi,\mathcal{O}_\phi)$ of an L-parameter $\phi$ for $G$ is defined in Section \ref{sec:vogan-infinitesimal-character}; the second component $\mathcal{O}_\phi$ is the classical Harish-Chandra infinitesimal character shared by every representation in the L-packet $\Pi_\phi$.

Our first result describes the behavior of $\Oinf$ under normalized parabolic induction (Theorem \ref{thm:parabolic-induction-infinitesimal-character}). Specifically, let $P = MU$ be a parabolic subgroup; for an irreducible admissible representation $\sigma$ of $M(\R)$, every irreducible constituent $\pi$ of $I_{P(\R)}^{G(\R)}(\sigma)$ satisfies
\[ \Oinf(\phi_\pi) = \Oinf(\iota_P \phi_\sigma). \]
Denoting by $\blocksim$ the block equivalence of representations (Definition \ref{def:block-equivalence}), we deduce that $\pi \blocksim \pi' \implies \Oinf(\phi_\pi) = \Oinf(\phi_{\pi'})$ (Corollary \ref{cor:general-necessity}).

The converse requires the geometry of parameters, which we review in Section \ref{sec:vogan-infinitesimal-character} and then use in Section \ref{sec:geometric-parameters}. Under the hypothesis that $G$ is quasisplit and every nonempty L-packet on $G(\R)$ is a singleton, the converse holds (Theorem \ref{thm:singleton-criterion}):
\[ \pi \blocksim \pi' \iff \Oinf(\phi)=\Oinf(\phi') \]
for $\pi, \pi' \in \Pi(G(\R))$ with parameters $\phi, \phi'$ respectively. Thus, the blocks in this case are precisely the fibers of $\pi \mapsto \Oinf(\phi_\pi)$. We then specialize this to $\GL(n)$ (Theorem \ref{thm:gln-criterion}), and Proposition \ref{prop:gln-multisets} makes it precise in terms of eigenvalues of $y_\phi$ and $\lambda_\phi$, which are certain elements attached to $\phi$ in Lemma \ref{lem:parameter-pair}.

Let $H$ be another connected reductive $\R$-group, and let $\rho: \Lgrp{G} \to \Lgrp{H}$ be an L-homomorphism. Theorem \ref{thm:functorial-infchar} states that $\Oinf(\phi) = \Oinf(\phi') \implies \Oinf(\rho\phi) = \Oinf(\rho\phi')$. The latter is then converted into block equivalence by Corollary \ref{cor:general-block-preservation} under an assumption \eqref{eqn:fixed-form-criterion} on $H$, which holds when $H = \GL(N)$.

Proposition \ref{prop:geometric-functoriality} records Andler's continuity of the induced map on geometric parameter spaces. For a finite-dimensional algebraic representation $\rho: \Lgrp{G} \to \GL(N,\CC)$, Corollary \ref{cor:general-block-preservation} applies with $H = \GL(N)$ and shows that the corresponding lift to $\GL(N,\R)$ preserves block equivalence.

Finally, we draw the consequences for local factors in Section \ref{sec:lifts}. Corollary \ref{cor:gamma-block-invariance} states that
\[
	\Oinf(\phi_\pi)=\Oinf(\phi_{\pi'}) \implies \gamma(s,\pi,\rho,\bpsi)=\gamma(s,\pi',\rho,\bpsi)
\]
and Corollary \ref{cor:parabolic-induction-gamma} gives the desired inductivity: every irreducible constituent $\pi$ of $I^{G(\R)}_{P(\R)}(\sigma)$ satisfies $\gamma(s, \pi, \rho, \bpsi) = \gamma(s, \sigma, \rho\iota_P, \bpsi)$, and the quotient of the corresponding Artin L-functions is entire.

\subsection{Strategy}
The proof of Theorem \ref{thm:parabolic-induction-infinitesimal-character} comprises three steps. First, the formalism of functoriality in \cite{ABV92} on the level of Grothendieck groups sends $[\sigma]$ to $[I^{G(\R)}_{P(\R)}(\sigma)]$. Second, \cite[Proposition 26.4(c)]{ABV92}, together with the occurrence of $\pi$ in the induced representation, gives $R_\phi \subset \overline{R_{\phi_\pi}}$ for $\phi = \iota_P\phi_\sigma$, where $R_\eta$ denotes the orbit attached to an L-parameter $\eta$. Third, the fiber
\[
	\Oinf^{-1}(\Oinf(\phi_\pi)) = \mathbf{X}\left(\Oinf(\phi_\pi), \Lgrp{G}\right)
\]
is closed in the geometric parameter space $\mathbf{X}\left(\Lgrp{G}\right)$ by \cite[Lemma 1.9, Propositions 6.13 and 6.16]{ABV92}. Since this fiber contains $R_{\phi_\pi}$, it also contains $\overline{R_{\phi_\pi}}$. The second step thus gives $R_\phi \subset \mathbf{X}\left(\Oinf(\phi_\pi), \Lgrp{G}\right)$, hence $\Oinf(\phi) = \Oinf(\phi_\pi)$.

As for Theorem \ref{thm:singleton-criterion}, the converse to Corollary \ref{cor:general-necessity} under the quasisplit singleton-packet hypothesis, we realize the fiber $\mathbf{X}\left(\mathfrak{O}, \Lgrp{G}\right) \subset \mathbf{X}\left(\Lgrp{G}\right)$ over $\mathfrak{O}$, by \cite[Proposition 6.10]{Vo93}, as an irreducible variety with finitely many $G^\vee$-orbits, hence with a unique open orbit $R_0$. By \eqref{eqn:geometric-orbits}, $R_0$ corresponds to an L-parameter $\phi_0$ with $\Oinf(\phi_0) = \mathfrak{O}$. The L-packet $\Pi_{\phi_0}$ is nonempty by \cite[Theorem 6.3(b)]{Vo93}; we denote its unique member by $\pi_0$.

For every $\pi \in \Pi(G(\R))$ with $\Oinf(\phi_\pi) = \mathfrak{O}$, the orbit $R_{\phi_\pi}$ lies in $\overline{R_0}$. The closure criterion \cite[Proposition 1.11]{ABV92} and the singleton-packet hypothesis then give $[I(\pi) : \pi_0] \neq 0$, hence $\pi \blocksim \pi_0$. This proves the desired converse.

The functoriality statement in Theorem \ref{thm:functorial-infchar} is a straightforward verification: every L-homomorphism $\rho$ carries $(y_\phi,\lambda_\phi)$ to $(\rho(y_\phi),\mathrm{d}\rho(\lambda_\phi))$.

Based on these results, Corollaries \ref{cor:gamma-block-invariance} and \ref{cor:parabolic-induction-gamma} follow easily by reducing to the inductivity of Godement--Jacquet $\gamma$-factors \cite[(4.4.3)]{Ja79}, as these representation-theoretic $\gamma$-factors are identified with their Artin counterparts by Theorem 5.1 of \textit{loc.\ cit.}; the entireness assertion in Corollary \ref{cor:parabolic-induction-gamma} (ii) additionally uses Andler's result on L-divisibility \cite[Théorème 2 (i)]{An94}.

\subsection{Acknowledgements}
The author is grateful to Dongming She for helpful conversations.

\subsection{Declarations}
\paragraph*{Use of AI}
The first draft was prepared by the large language model Kimi K3.1 Pro, running within Kimi Code, whereas the basic ideas were provided by the author. The draft has since been audited and substantially revised by the author, who takes full responsibility for the present work, with the assistance of AI tools.

\paragraph*{Funding}
This research is supported by the National Natural Science Foundation of China, Grant Numbers 11922101 and 12321001.

\paragraph*{Data Availability}
No datasets were generated or analyzed during the current study.

\paragraph*{Conflict of Interest}
The author declares no conflict of interest.

\section{Vogan's infinitesimal character and geometric parameter space}\label{sec:vogan-infinitesimal-character}
The constructions reviewed below involve only the L-group $\Lgrp{G}$.

For $\lambda\in\mathfrak{g}^\vee$, put $e(\lambda)=\exp(2\pi i\lambda) \in G^\vee$. The following description is \cite[Lemma 6.4 and Corollary 6.5]{Vo93}.

\begin{lemma}\label{lem:parameter-pair}
	There is a bijection between $G^\vee$-conjugacy classes of L-parameters $\phi:\WR\to\Lgrp{G}$ and simultaneous $G^\vee$-conjugacy classes of pairs
	\[ (y, \lambda) \in \left( \Lgrp{G}\smallsetminus G^\vee \right) \times \mathfrak{g}^\vee \]
	such that $\lambda$ is semisimple and
	\begin{equation}\label{eqn:pair-conditions}
		[\lambda, \Ad(y)\lambda] = 0, \quad y^2 = e(\lambda).
	\end{equation}
	The pair attached to $\phi$ is denoted by $(y_\phi,\lambda_\phi)$. It determines $\phi$ by
	\begin{equation}\label{eqn:parameter-pair}
		\begin{aligned}
			\phi: \WR & \to \Lgrp{G} \\
			z & \mapsto z^{\lambda_\phi} \bar{z}^{\,\Ad(y_\phi)\lambda_\phi} \quad (z \in \CC^\times), \\
			j & \mapsto e^{-\pi i\lambda_\phi}y_\phi .
		\end{aligned}
	\end{equation}
	Here $z^{\lambda_\phi}:=\exp((\log z)\lambda_\phi)$, and the convention for $\bar{z}$ is similar with the requirement that $\log \bar{z} = \overline{\log z}$. The product in \eqref{eqn:parameter-pair} is independent of the branch.
	
	Conversely, $\phi$ determines $(y_\phi, \lambda_\phi)$ by taking $\lambda_\phi$ to be the holomorphic part of the differential of $\phi|_{\CC^\times}$ and setting
	\begin{equation}\label{eqn:y-from-phi}
		y_\phi = e^{\pi i\lambda_\phi}\phi(j).
	\end{equation}
\end{lemma}
\begin{proof}
	First, let us check $z^{\lambda_\phi} \bar{z}^{\,\Ad(y_\phi)\lambda_\phi}$ is independent of the choice of branches for $\log z$. If $\log z$ is changed by $2\pi i k$ where $k \in \Z$, then that of $\log \bar{z}$ is changed by $-2\pi i k $; their product is then multiplied by
	\[ \exp\left( 2\pi i k(\lambda_\phi - \Ad(y_\phi)\lambda_\phi) \right) = 1, \]
	since $e(\Ad(y_\phi)\lambda_\phi) = \Ad(y_\phi)y_\phi^2 = y_\phi^2 = e(\lambda_\phi)$ by \eqref{eqn:pair-conditions}.

	By \cite[Lemma 6.4]{Vo93}, we have the bijection between continuous homomorphisms $\WR \to \Lgrp{G}$ and pairs $(y, \lambda)$ satisfying \eqref{eqn:pair-conditions}; Corollary 6.5 of \textit{loc.\ cit.} then imposes the semisimplicity of $\lambda$ and the condition $y \notin G^\vee$. More precisely, the holomorphic part of the differential of $\phi|_{\CC^\times}$ is $\lambda_\phi$, and the anti-holomorphic part is $\Ad(y_\phi)\lambda_\phi$. Finally, \eqref{eqn:y-from-phi} is obtained by multiplying the formula for $\phi(j)$ by $e^{\pi i\lambda_\phi}$, and conjugating a parameter conjugates its pair by the same element of $G^\vee$.
\end{proof}

\begin{definition}\label{def:vogan-infinitesimal-character}
	Following \cite[(6.6)]{Vo93}, we define Vogan's infinitesimal character attached to an L-parameter $\phi$ by
	\begin{gather*}
		\Oinf(\phi) = (Y_\phi, \mathcal{O}_\phi), \\
		\mathcal{O}_\phi := \Ad(G^\vee)\lambda_\phi,
		\quad
		Y_\phi := \Ad(G^\vee) y_\phi .
	\end{gather*}
	More generally, we define Vogan's infinitesimal character for $G$ to be a pair $\mathfrak{O} = (Y, \mathcal{O})$ consisting of a semisimple $G^\vee$-conjugacy class $\mathcal{O}$ in $\mathfrak{g}^\vee$ and a semisimple $G^\vee$-conjugacy class $Y$ in $\Lgrp{G} \smallsetminus G^\vee$, such that
	\[ Y^2 := \{y^2 : y \in Y \} = e(\mathcal O) := \{e(\lambda) : \lambda \in \mathcal{O}\}. \]
	Denote this common conjugacy class in $G^\vee$ by $C(\mathfrak{O})$.
\end{definition}

Note that an equality $\Oinf(\phi) = \Oinf(\phi')$ means
\[ \lambda_{\phi'} = \Ad(g)\lambda_\phi, \quad y_{\phi'} = \Ad(h)y_\phi \]
for some $g, h \in G^\vee$, possibly distinct. \cite[Proposition 7.4]{Vo93} identifies $\mathcal{O}_\phi$ with the common classical Harish-Chandra infinitesimal character shared by every representation with L-parameter $\phi$.

We now move to the definition of the geometric parameter space. For a semisimple element $\lambda \in \mathfrak{g}^\vee$ and an integer $n\in\Z$, put
\[ \mathfrak{g}^\vee(\lambda)_n = \{\mu \in \mathfrak{g}^\vee : [\lambda, \mu] =n\mu \},
\quad \mathfrak{n}(\lambda) = \bigoplus_{n \geq 1} \mathfrak{g}^\vee(\lambda)_n. \]
Put $U(\lambda) = \exp(\mathfrak n(\lambda))$. We define the \emph{canonical flat} through $\lambda$ to be the affine subspace
\[ F(\lambda) = \Ad(U(\lambda))\lambda = \lambda + \mathfrak{n}(\lambda) \subset \mathfrak{g}^\vee. \]

Observe that every element of $F(\lambda)$ is semisimple. Put
\[ \mathcal{F}(\mathfrak{g}^\vee) = \{ F(\lambda) : \lambda \in \mathfrak{g}^\vee \;\text{semisimple} \}. \]
For every semisimple conjugacy class $\mathcal{O}$ in $\mathfrak{g}^\vee$, write $\mathcal{F}(\mathcal{O}) = \{ F(\lambda) : \lambda\in\mathcal{O}\}$. By \cite[Proposition 5.11]{Vo93}, canonical flats partition $\mathcal{O}$, and $e$ is constant on each canonical flat. Thus for $\Lambda \in \mathcal{F}(\mathcal O)$ we may define
\[ e(\Lambda) := e(\lambda) \quad (\lambda \in \Lambda), \]
and obtain a map $e:\mathcal F(\mathcal O)\to e(\mathcal O)$.

The following is \cite[Lemmas 1.8 and 1.9]{ABV92}.

\begin{definition-proposition}
	The \emph{geometric parameter space} for $\Lgrp{G}$ is defined to be the set
	\[ \mathbf{X}\left(\Lgrp{G}\right) := \left\{ (y, \Lambda) : y \in \Lgrp{G}\smallsetminus G^\vee, \;
	\Lambda \in \mathcal{F}(\mathfrak{g}^\vee),\; y^2=e(\Lambda) \right\}. \]
	For a semisimple $G^\vee$-conjugacy class $\mathcal{O} \subset \mathfrak{g}^\vee$, we define
	\[ \mathbf{X}\left(\mathcal{O}, \Lgrp{G}\right) := \left\{ (y, \Lambda) \in \mathbf{X}\left(\Lgrp{G}\right): \Lambda \in \mathcal F(\mathcal O) \right\}. \]
	There is an evident structure of smooth algebraic $\CC$-variety on $\mathbf{X}\left(\mathcal{O}, \Lgrp{G}\right)$, and $G^\vee$ acts on it by
	\[ g\cdot(y,\Lambda) = (\Ad(g)y,\Ad(g)\Lambda), \quad \Ad(g)\Lambda = \{\Ad(g)\mu:\mu\in\Lambda\} \]
	with finitely many orbits. We topologize $\mathbf{X}\left(\Lgrp{G}\right)$ by declaring each subspace $\mathbf{X}\left(\mathcal{O}, \Lgrp{G}\right)$ to be open and closed.
\end{definition-proposition}

We write $\Phi(G)$ for the set of $G^\vee$-conjugacy classes of L-parameters $\phi: \WR \to \Lgrp{G}$. Lemma \ref{lem:parameter-pair} gives a bijection
\begin{equation}\label{eqn:bijection-Phi}
	G^\vee \backslash \mathbf{X}\left(\Lgrp{G}\right) \xleftrightarrow{1:1} \Phi(G),
\end{equation}
and Vogan's infinitesimal character becomes a $G^\vee$-invariant map
\[ \Oinf: \mathbf{X}\left(\Lgrp{G}\right) \to \left( G^\vee \backslash (\Lgrp{G} \smallsetminus G^\vee) \right) \times \left( G^\vee \backslash \mathfrak{g}^\vee \right), \]
where all quotients are taken in the set-theoretic sense. Given $\mathfrak{O} = (Y, \mathcal{O})$ as in Definition \ref{def:vogan-infinitesimal-character}, we set
\[ \Phi(\mathfrak O, G) = \{ [\phi] \in \Phi(G) : \Oinf(\phi) = \mathfrak{O} \}. \]

\begin{definition}\label{def:geometric-parameter-space}
	The \emph{geometric parameter space} at $\mathfrak{O} = (Y, \mathcal O)$ is
	\[ \mathbf{X}\left(\mathfrak O,\Lgrp{G}\right) = \{ (y,\Lambda) : y\in Y, \; \Lambda \in \mathcal{F}(\mathcal O), \; y^2=e(\Lambda) \} = Y \underset{C(\mathfrak{O})}{\times} \mathcal{F}(\mathcal{O}). \]
\end{definition}

The above is \cite[Definition 6.9]{Vo93}. Proposition 6.11 of \textit{loc.\ cit.} shows that $\phi \mapsto (y_\phi, F(\lambda_\phi))$ induces a bijection
\begin{equation}\label{eqn:geometric-orbits}
	G^\vee\backslash \mathbf{X}\left(\mathfrak{O}, \Lgrp{G}\right) \xleftrightarrow{1:1} \Phi(\mathfrak{O}, G).
\end{equation}

The following description is given by \cite[Proposition 6.10]{Vo93}.

\begin{proposition}\label{prop:flag-model}
	Fix $c \in C(\mathfrak{O})$, an element $y \in Y$ with $y^2 = c$, and $\Lambda_0 \in \mathcal{F}(\mathcal{O})$ with $e(\Lambda_0) = c$. Put
	\[ G^\vee(c)=Z_{G^\vee}(c), \quad K(y)=Z_{G^\vee}(y). \]
	For $\lambda_0 \in \Lambda_0$, let $L(\lambda_0) = Z_{G^\vee}(\lambda_0)$ and $P(\Lambda_0) = L(\lambda_0)U(\lambda_0)$; the parabolic subgroup $P(\Lambda_0) \subset G^\vee(c)$ depends only on $\Lambda_0$. Let $\mathcal{P}$ be the projective variety of parabolic subgroups of $G^\vee(c)$ conjugate to $P(\Lambda_0)$. Define
	\[ G^\vee \underset{K(y)}{\times} \mathcal{P} :=(G^\vee \times \mathcal{P})/K(y),
	\]
	where $k \in K(y)$ acts on $G^\vee \times \mathcal{P}$ by $(g, Q) \mapsto (gk^{-1},kQ)$. Then there is a $G^\vee$-equivariant isomorphism
	\begin{equation}\label{eqn:induced-space}
		\mathbf{X}\left(\mathfrak{O}, \Lgrp{G}\right) \simeq G^\vee \underset{K(y)}{\times} \mathcal{P}.
	\end{equation}
	There are only finitely many $G^\vee$-orbits on either side of \eqref{eqn:induced-space}. The variety $\mathbf{X}\left(\mathfrak{O}, \Lgrp{G}\right)$ is irreducible, thus has a unique open dense $G^\vee$-orbit $R_0$.
\end{proposition}
\begin{proof}
	The isomorphism \eqref{eqn:induced-space} and the finiteness of orbits are given by \cite[Proposition 6.10]{Vo93}. Since $G^\vee$ and $\mathcal{P}$ are both irreducible, so is $G^\vee \underset{K(y)}{\times} \mathcal{P}$. The existence and uniqueness of $R_0$ follow at once.
\end{proof}

The following is \cite[Definitions 1.16--1.17]{ABV92}.

\begin{definition}\label{def:complete-geometric-parameter}
	A pair $(R, \mathcal{V})$ is said to be a \emph{complete geometric parameter} for $\Lgrp{G}$ if $R$ is a $G^\vee$-orbit on $\mathbf{X}\left(\Lgrp{G}\right)$ and $\mathcal{V}$ is a simple $\widetilde{G^\vee}$-equivariant local system on $R$ for some connected finite covering $q: \widetilde{G^\vee} \to G^\vee$ of algebraic $\CC$-groups.
	
	Alternatively, this can be phrased in terms of equivariance under the universal algebraic cover $(G^\vee)^{\mathrm{alg}} = \varprojlim \widetilde{G^\vee}$, which is a pro-algebraic $\CC$-group.
\end{definition}

\section{Blocks and complete L-parameters}\label{sec:blocks}
We begin by fixing the representation-theoretic setup.

\begin{definition}
	Denote by $\mathrm{Adm}(G(\R))$ the abelian category of finite-length admissible representations of $G(\R)$.
\end{definition}

Recall that for an irreducible $\pi$ in $\mathrm{Adm}(G(\R))$, we denote by $I(\pi)$ the standard module having $\pi$ as its Langlands quotient.

\begin{definition}\label{def:block-equivalence}
	For objects $N, \pi$ of $\mathrm{Adm}(G(\R))$ such that $\pi$ is irreducible, we write $[N : \pi]$ for the number of composition factors isomorphic to $\pi$ in $N$. We define the \emph{Bruhat relation} $\preceq$ on $\Pi(G(\R))$ by
	\[ \pi' \preceq \pi \iff [I(\pi') : \pi] \neq 0. \]
	\emph{Block equivalence} is defined to be the equivalence relation generated by $\preceq$; the corresponding equivalence classes are called \emph{blocks} (see \cite[Definition 1.14]{Vo82}).
\end{definition}

Vogan's equivalent formulation \cite[Chapter 9, \S 2, Definition 9.2.1]{Vo81} states that $\pi \blocksim \sigma$ exactly when there exist an integer $r \geq 0$ and irreducible admissible representations $\pi = \pi_0, \ldots, \pi_r = \sigma$ such that, for every $0 \leq i < r$,
\[ \operatorname{Ext}^1_{\mathrm{Adm}(G(\R))}(\pi_i, \pi_{i+1}) \neq 0 \quad\text{or}\quad \operatorname{Ext}^1_{\mathrm{Adm}(G(\R))}(\pi_{i+1}, \pi_i)\neq0.
\]

To every irreducible $\pi$, the Archimedean local Langlands correspondence attaches an L-parameter
\[ \phi_\pi:\WR\longrightarrow\Lgrp{G} \]
that is unique up to $G^\vee$-conjugacy. The fibers of $\pi \mapsto \phi_\pi$ are called L-packets. Moreover, $\pi$ is tempered if and only if $\phi_\pi$ is bounded, and the general local Langlands correspondence reduces to the tempered case via the theory of Langlands quotients.

In order to describe the internal structure of L-packets, we turn to the geometric parameter space. Let $G^*$ be a quasisplit connected reductive $\R$-group in the same inner class as $G$, and denote by $\mathrm{conj} \in \GalR$ the complex conjugation. Following \cite[\S 5.2, p.~595]{Ka16}, we define a \emph{strong real form} of $G^*(\CC) \rtimes \GalR$ to be an element
\[ \delta \in G^*(\CC)\mathrm{conj} \subset G^*(\CC) \rtimes \GalR \]
such that $\delta^2 \in Z_{G^*}$ is of finite order. We define its associated group of real points by
\[ G^*(\delta, \R) := \{ g \in G^*(\CC) : \delta g \delta^{-1} = g \}. \]
Two strong real forms $\delta$ and $\delta'$ are said to be equivalent when there exists $g \in G^*(\CC)$ such that $\delta' = g\delta g^{-1}$. Choose $\delta$ so that $G(\R)$ is identified with $G^*(\delta, \R)$; see \cite[Definition 1.13 or Chapter 2]{ABV92} or \cite[\S 2]{Vo93}. Below we recapitulate \cite[Theorem 1.18]{ABV92}.

\begin{theorem}\label{thm:ABV}
	Let $\Pi(G(\R))$ be the set of isomorphism classes of irreducible admissible representations of $G(\R)$. There is a natural injection
	\[ \Pi(G(\R)) \hookrightarrow \left\{ (R, \mathcal{V}): \text{complete geometric parameters for $\Lgrp{G}$} \right\}; \]
	see Definition \ref{def:complete-geometric-parameter} for the right hand side. If $R$ corresponds to $[\phi] \in \Phi(G)$ via \eqref{eqn:bijection-Phi}, then those $\pi \in \Pi(G(\R))$ whose image is of the form $(R, \mathcal{V})$ for some $\mathcal{V}$ are exactly the members of the L-packet $\Pi_\phi$.
\end{theorem}

To obtain a bijection, one should enlarge the left hand side of Theorem \ref{thm:ABV} to $\coprod_{[\delta]} \Pi(G^*(\delta, \R))$, where the disjoint union runs over equivalence classes $[\delta]$ of strong real forms of $G^*(\CC) \rtimes \GalR$, as in \textit{loc.\ cit.} In this article, we only consider representations of $G(\R)$.

\begin{remark}
	We make no direct use of the covering formalism \cite[\S 10]{ABV92} on the $G(\R)$-side throughout this work.
\end{remark}

\section{Parabolic inductions}\label{sec:parabolic-induction}
Retain the assumptions and choices from \S\S\ref{sec:vogan-infinitesimal-character}--\ref{sec:blocks}.

\begin{theorem}\label{thm:parabolic-induction-infinitesimal-character}
	Let $P = MU$ be a parabolic subgroup of $G$. Let $\sigma$ be an irreducible admissible representation of $M(\R)$, with L-parameter $\phi_\sigma$, and put $\phi = \iota_P \phi_\sigma$ where $\iota_P: \Lgrp{M} \to \Lgrp{G}$ is the natural embedding. Then every irreducible constituent $\pi$ of $I^{G(\R)}_{P(\R)}(\sigma)$ satisfies
	\[ \Oinf(\phi_\pi) = \Oinf(\phi). \]
	As a consequence, all irreducible constituents of $I^{G(\R)}_{P(\R)}(\sigma)$ have the same value of Vogan's infinitesimal character.
\end{theorem}
\begin{proof}
	Fix an irreducible constituent $\pi$; put $Y := Y_{\phi_\pi}$ and $\mathcal{O} := \mathcal{O}_{\phi_\pi}$ (Definition \ref{def:vogan-infinitesimal-character}). It suffices to show that:
	\begin{enumerate}[(i)]
		\item the $G^\vee$-orbit of $\phi$ in $\mathbf{X}\left(\Lgrp{G}\right)$ lies in the closure of the orbit of $\phi_\pi$, and this closure is contained in the closed subset of $\mathbf{X}\left(\Lgrp{G}\right)$ cut out by $\Oinf(\cdot) = \Oinf(\phi_\pi)$;
		\item $Y_\phi=Y$ and $\mathcal O_\phi=\mathcal O$.
	\end{enumerate}

	We begin with (i) via the formalism of functoriality in \cite{ABV92}. Relative to $\iota_P$, the functoriality homomorphism from \cite[Proposition 1.37]{ABV92} takes the form
	\[ \iota_{P, *}: K\Pi(M(\R)) \to \overline{K}\Pi(G(\R)) \]
	where $K\Pi(M(\R))$ is the usual Grothendieck group of finite-length representations of $M(\R)$, whilst $\overline{K}\Pi(G(\R))$ allows possibly infinite formal integer combinations of irreducible representations; see \cite[Corollary 1.26]{ABV92}. Here we consider only representations of $M(\R)$ and $G(\R)$ themselves.
	
	By \cite[pp.~23--24]{ABV92}, the homomorphism $\iota_{P, *}$ implements normalized parabolic induction. Denoting by $[\cdot]$ the classes of representations in Grothendieck groups, $\iota_{P, *}$ lands in $K\Pi(G(\R))$ and satisfies
	\begin{equation}\label{eqn:parabolic-induction-grothendieck}
		\iota_{P, *}[\sigma] = \left[I^{G(\R)}_{P(\R)}(\sigma) \right].
	\end{equation}

	For any L-parameter $\eta$ for $M$ (resp.\ $\xi$ for $G$), let $R_\eta \subset \mathbf{X}\left(\mathcal{O}_\eta, \Lgrp{M}\right)$ (resp.\ $R_\xi \subset \mathbf{X}\left(\mathcal{O}_\xi, \Lgrp{G}\right)$) be the corresponding orbit under the dual group. The L-homomorphism $\iota_P$ induces $\mathbf{X}\left(\iota_P\right): \mathbf{X}\left(\Lgrp{M}\right) \to \mathbf{X}\left(\Lgrp{G}\right)$ that is equivariant for $M^\vee \hookrightarrow G^\vee$. It satisfies $\mathbf{X}\left(\iota_P\right)(R_{\phi_\sigma}) = R_\phi$ by \cite[(7.19)(b)]{ABV92}.

	In the present single-real-form setting, \cite[Proposition 26.4(c)]{ABV92} says that if $\mathbf{X}\left(\iota_P\right)(R_{\phi_\sigma}) \not\subset \overline{R_{\phi_\pi}}$, then $[\pi]$ has coefficient zero in the expansion of $\iota_{P, *}[\sigma]$ into irreducibles. Since $\pi$ occurs in $I^{G(\R)}_{P(\R)}(\sigma)$, the contrapositive thus gives the assertion (i).

	Next, put $\mathfrak{O} = (Y, \mathcal{O})$. Definition \ref{def:geometric-parameter-space} gives
	\[ \Oinf^{-1}(Y, \mathcal{O}) = \mathbf{X}\left(\mathfrak{O}, \Lgrp{G}\right). \]
	Since $Y^2 = C(\mathfrak{O})$, the $G^\vee$-orbit $Y$ is one of the $G^\vee$-orbits $\mathcal{I}_i(\mathcal{O})$ considered in \cite[Proposition 6.13 and Proposition 6.16]{ABV92}, and the latter cited result makes $\mathbf{X}\left(\mathfrak{O}, \Lgrp{G}\right) = \mathbf{X}_i\left(\mathcal{O}, \Lgrp{G}\right)$ a closed subvariety of $\mathbf{X}\left(\mathcal{O}, \Lgrp{G}\right)$, hence closed in $\mathbf{X}\left(\Lgrp{G}\right)$. Since it contains $R_{\phi_\pi}$, it contains $\overline{R_{\phi_\pi}}$ as well. Thus (i) gives $R_\phi \subset \mathbf{X}\left(\mathfrak{O}, \Lgrp{G}\right)$, proving (ii).
\end{proof}

The following statement has been given in \cite[Proposition 7.7]{Vo93} without complete proof.

\begin{corollary}\label{cor:general-necessity}
	Let $\pi$ and $\pi'$ be irreducible admissible representations of $G(\R)$, with L-parameters $\phi_\pi$ and $\phi_{\pi'}$. Then
	\begin{equation}\label{eqn:general-necessity}
		\pi \blocksim \pi' \implies \Oinf(\phi_\pi) = \Oinf(\phi_{\pi'}).
	\end{equation}
	In particular, every block is contained in a fiber of $\Oinf$.
\end{corollary}
\begin{proof}
	It suffices to show that the generating relation for block equivalence preserves $\Oinf$. If $[I(\pi') : \pi] \neq 0$, applying Theorem \ref{thm:parabolic-induction-infinitesimal-character} to $I(\pi')$ gives $\Oinf(\phi_{\pi'}) = \Oinf(\phi_\pi)$.
\end{proof}

\section{Geometric parameters and sufficient conditions}\label{sec:geometric-parameters}
The main goal of this section is to prove that Vogan's infinitesimal character determines the block when $G(\R)$ is quasisplit and every nonempty L-packet on $G(\R)$ is a singleton (Theorem \ref{thm:singleton-criterion}).

We shall use the spaces $\mathbf{X}\left(\mathcal{O}, \Lgrp{G}\right)$ from \S\ref{sec:vogan-infinitesimal-character}; fixing $Y$ gives the subspace in Definition \ref{def:geometric-parameter-space}. We record the following equivalence from \cite[Proposition 1.11]{ABV92}.

\begin{proposition}\label{prop:closure-criterion}
	Suppose $G$ is quasisplit. Let $\mathcal{O} \subset \mathfrak{g}^\vee$ be a semisimple $G^\vee$-conjugacy class, and let $\phi$ and $\phi'$ be L-parameters of the same classical infinitesimal character $\mathcal{O}$; let $R, R' \subset \mathbf{X}\left(\mathcal{O}, \Lgrp{G}\right)$ be the corresponding $G^\vee$-orbits, respectively. The following are equivalent:
	\begin{enumerate}[(i)]
		\item $R \subset \overline{R'}$;
		\item there exist $\pi \in \Pi_\phi$ and $\pi' \in \Pi_{\phi'}$ such that $\pi'$ is a composition factor of $I(\pi)$, where $I(\pi)$ denotes the standard module with Langlands quotient $\pi$.
	\end{enumerate}
\end{proposition}

In Proposition \ref{prop:closure-criterion}, the standard module in (ii) is attached to the parameter whose orbit occurs on the left of (i). This orientation matters in the next proof.

\begin{theorem}\label{thm:singleton-criterion}
	Suppose that $G$ is quasisplit and that every nonempty L-packet for $G(\R)$ is a singleton. Let $\pi$ and $\pi'$ be irreducible admissible representations of $G(\R)$ with parameters $\phi = \phi_\pi$ and $\phi' = \phi_{\pi'}$, respectively. Then
	\begin{equation}\label{eqn:singleton-criterion}
		\pi \blocksim \pi' \iff \Oinf(\phi) = \Oinf(\phi').
	\end{equation}
	Thus, the blocks are precisely the fibers of $\pi \mapsto \Oinf(\phi_\pi)$ on irreducible admissible representations.
\end{theorem}
\begin{proof}
	The direction ($\implies$) follows from Corollary \ref{cor:general-necessity}. For ($\impliedby$), fix $\mathfrak{O} = (Y, \mathcal{O})$ and let $R_0 \subset \mathbf{X}\left(\mathfrak{O}, \Lgrp{G}\right)$ be the unique open orbit supplied by Proposition \ref{prop:flag-model}, which corresponds by \eqref{eqn:geometric-orbits} to an L-parameter $\phi_0$ with $\Oinf(\phi_0) = \mathfrak{O}$. The L-packet $\Pi_{\phi_0}$ is nonempty because $G$ is quasisplit, by \cite[Theorem 6.3 (b)]{Vo93}. We denote the unique member of $\Pi_{\phi_0}$ by $\pi_0$.

	Now let $\pi$ be any irreducible admissible representation whose L-parameter $\phi$ satisfies $\Oinf(\phi) = \mathfrak{O}$, and let $R \subset \mathbf{X}\left(\mathfrak{O}, \Lgrp{G}\right)$ be the corresponding orbit. Then $R \subset \overline{R_0}$. Proposition \ref{prop:closure-criterion}, applied with $R' = R_0$, gives $\pi' \in \Pi_\phi$ and $\pi'_0 \in \Pi_{\phi_0}$ such that $\pi'_0$ is a composition factor of the standard module $I(\pi')$ with Langlands quotient $\pi'$. By hypothesis, $\pi' = \pi$ and $\pi'_0 = \pi_0$. Hence $[I(\pi) : \pi_0] \neq 0$, and thus $\pi \blocksim \pi_0$.
\end{proof}

\section{The case of \texorpdfstring{$\GL(n,\R)$}{GL(n,R)}}\label{sec:gln}
Our goal here is to specialize Theorem \ref{thm:singleton-criterion} to $\GL(n,\R)$ and translate it into a criterion on eigenvalue multisets (Proposition \ref{prop:gln-multisets}).

Take $G = \GL(n)$. Its L-group is
\[ \Lgrp{G} \simeq \GL(n,\CC) \times\GalR . \]
The group $G$ is quasisplit and its L-packets are singletons. The Archimedean local Langlands correspondence thus becomes a bijection between $\Pi(\GL(n,\R))$ and the set of equivalence classes of continuous representations $\varphi: \WR \to \GL(n,\CC)$ with semisimple image. Specifically, we identify the representation $\varphi$ with the L-parameter $\phi: w \mapsto (\varphi(w), p(w)) \in \GL(n,\CC) \times \GalR$, where $p: \WR \to \GalR$ is the natural homomorphism.

Theorem \ref{thm:singleton-criterion} thus specializes to the following statement.

\begin{theorem}\label{thm:gln-criterion}
	Let $\pi, \pi' \in \Pi(\GL(n,\R))$ have L-parameters $\phi, \phi'$, respectively. Then
	\[ \pi \blocksim \pi' \iff Y_\phi = Y_{\phi'} \;\text{and}\; \mathcal{O}_\phi = \mathcal{O}_{\phi'}. \]
	Here $Y_\phi$ is viewed as a $\GL(n,\CC)$-conjugacy class by projecting $\GL(n,\CC) \times \{ \mathrm{conj} \}$ to its first factor, where $\mathrm{conj} \in \GalR \smallsetminus \{\identity\}$.
\end{theorem}

Recall from Section \ref{sec:intro} the continuous homomorphism $\chi_{a,\epsilon}: \WR \to \CC^\times$, where $a \in \CC$ and $\epsilon \in \{0, 1\}$, given by
\[ \chi_{a, \epsilon}(z) = (z\bar z)^a \quad (z \in \CC^\times), \quad \chi_{a,\epsilon}(j) = (-1)^{\epsilon}. \]
Thus the character $x \mapsto |x|^a \sgn(x)^{\epsilon}$ of $\R^\times$ corresponds to $\chi_{a, \epsilon}$.

In this normalization, the trivial representation of $\GL(n,\R)$ has parameter
\[ \bigoplus_{j=1}^{n} \chi_{(n+1-2j)/2, 0}. \]
Indeed, the trivial representation is the Langlands quotient of the normalized parabolic induction of the character
\[ (t_1, \ldots, t_n) \mapsto \prod_{j=1}^n |t_j|^{(n+1-2j)/2} \]
from the standard maximal torus.

For $u, v \in \CC$ such that $u - v \in \Z \smallsetminus \{0\}$, we define $\xi_{u,v}: \CC^\times \to \CC^\times$ by
\[ \xi_{u,v}(z) = z^u \bar{z}^v := |z|^{u+v} e^{i(u-v)\theta},
\quad z = |z| e^{i\theta}, \; \theta \in \R. \]
The condition on $u-v$ makes this independent of the choice of $\theta$. We define the representation
\[ I_{u,v} := \Ind_{\CC^\times}^{\WR} \xi_{u, v}, \]
which still has semisimple image. Indeed, there exists a basis for the underlying space of $I_{u, v}$, in which
\begin{equation}\label{eqn:Iuv}
	I_{u,v}(z) = \begin{pmatrix}
		z^u \bar{z}^v & 0 \\
		0 & z^v \bar{z}^u
	\end{pmatrix}, \quad
	I_{u,v}(j)= \begin{pmatrix}
		0 & (-1)^{u-v} \\
		1 & 0
	\end{pmatrix}.
\end{equation}

Every $\varphi: \WR \to \GL(n,\CC)$ that corresponds to an L-parameter decomposes as
\begin{equation}\label{eqn:direct-sum}
	\varphi \simeq \bigoplus_{a=1}^r \chi_{s_a, \epsilon_a} \oplus \bigoplus_{b=1}^{m} I_{u_b, v_b}, \quad r + 2m = n,
\end{equation}
where $r, m \geq 0$, $s_a, u_b, v_b \in \CC$, $\epsilon_a \in \{0, 1\}$, and $u_b - v_b \in \Z \smallsetminus \{0\}$ for all $a, b$.

\begin{definition}
	For a semisimple complex square matrix $A$, we denote by $\Eig(A)$ its multiset of eigenvalues, and by $\uplus$ the union of multisets.
\end{definition}

\begin{lemma}\label{lem:gln-pair}
	In the direct sum \eqref{eqn:direct-sum}, representatives can be chosen so that
	\begin{equation}\label{eqn:gln-lambda}
		\lambda_\phi = \operatorname{diag}(s_1, \ldots, s_r, u_1, v_1, \ldots, u_m, v_m)
	\end{equation}
	and $y_\phi$ is block diagonal with one-dimensional blocks
	\begin{equation}\label{eqn:y-one-dimensional}
		(-1)^{\epsilon_a} e^{\pi i s_a} \quad (1\leq a\leq r)
	\end{equation}
	and two-dimensional blocks
	\begin{equation}\label{eqn:y-two-dimensional}
		y_b = \begin{pmatrix}
			0 & (-1)^{u_b - v_b} e^{\pi i u_b} \\
			e^{\pi i v_b} & 0
		\end{pmatrix} \quad (1 \leq b \leq m).
	\end{equation}
	Each $y_b$ is semisimple, has trace zero, and satisfies
	\[ y_b^2 = e^{2\pi i u_b} 1_{2 \times 2} = e^{2\pi i v_b} 1_{2 \times 2}. \]
	Thus, if $\alpha_b \in \CC^\times$ is chosen so that $\alpha_b^2 = e^{2\pi i u_b}$, then $\Eig(y_b)=\{\alpha_b, -\alpha_b\}$.
\end{lemma}
\begin{proof}
	We treat the two kinds of summands separately. For $\chi_{a,\epsilon}$, Lemma \ref{lem:parameter-pair} gives $\lambda=a$ and $y=e^{\pi i a}\chi_{a,\epsilon}(j)$. For $I_{u,v}$, choose a basis so that \eqref{eqn:Iuv} holds. Then $\lambda=\operatorname{diag}(u,v)$, and \eqref{eqn:y-from-phi} gives \eqref{eqn:y-two-dimensional}. For the $b$-th block, put $d_b = u_b - v_b$; denote by $1_{2 \times 2}$ the identity $2 \times 2$-matrix. Direct multiplication then gives
	\[ y_b^2 = (-1)^{d_b} e^{\pi i(u_b+v_b)} 1_{2 \times 2} = e^{2\pi i u_b} 1_{2 \times 2}, \]
	and $e^{2\pi i u_b} = e^{2\pi i v_b}$ because $d_b \in \Z$. It follows that $\Eig(y_b)$ consists of the two distinct square-roots of $e^{2\pi i u_b}$. Taking direct sums proves \eqref{eqn:gln-lambda} and the block-diagonal description of $y_\phi$.
\end{proof}

\begin{proposition}\label{prop:gln-multisets}
	For $\phi$ as in \eqref{eqn:direct-sum} and $\alpha_b$ as in Lemma \ref{lem:gln-pair}, we have
	\begin{align}
		\Eig(\lambda_\phi) & = \{s_a : 1 \leq a \leq r \} \uplus \{ u_b, v_b : 1 \leq b \leq m\}, \label{eqn:exponent-multiset}\\
		\Eig(y_\phi) & =\{ (-1)^{\epsilon_a} e^{\pi i s_a} : 1 \leq a \leq r \} \uplus \{\alpha_b, -\alpha_b : 1 \leq b \leq m\}.\label{eqn:y-eigenvalue-multiset}
	\end{align}
	Consequently, for $\pi, \pi' \in \Pi(\GL(n,\R))$ with L-parameters $\phi, \phi'$ respectively, we have
	\[ \pi \blocksim \pi' \iff \Eig(\lambda_\phi) = \Eig(\lambda_{\phi'}) \;\text{and}\; \Eig(y_\phi) = \Eig(y_{\phi'}). \]
\end{proposition}
\begin{proof}
	The two multiset formulas are immediate from Lemma \ref{lem:gln-pair}. Both $\lambda_\phi$ and $y_\phi$ are semisimple, so their $\GL(n,\CC)$-conjugacy classes are determined by their multisets of eigenvalues. Hence the last assertion reduces to Theorem \ref{thm:gln-criterion}.
\end{proof}

\section{Functoriality along L-homomorphisms}\label{sec:functoriality}
Having fixed $G$, let $H$ be another connected reductive $\R$-group with L-group $\Lgrp{H}$, and let
\[ \rho: \Lgrp{G} \to \Lgrp{H} \]
be an L-homomorphism. We write $\mathrm{d}\rho: \mathfrak{g}^\vee \to \mathfrak{h}^\vee$ for its differential. Composition with $\rho$ gives a map $\Phi(G) \to \Phi(H)$.

\begin{lemma}\label{lem:pair-functoriality}
	Let $\phi$ be an L-parameter for $G$. If $\phi$ corresponds to $(y, \lambda)$ under Lemma \ref{lem:parameter-pair}, then the L-parameter $\rho\phi$ for $H$ corresponds to
	\begin{equation}\label{eqn:lifted-pair}
		\lambda_{\rho\phi}=\mathrm{d}\rho(\lambda), \quad y_{\rho\phi}=\rho(y).
	\end{equation}
\end{lemma}
\begin{proof}
	We substitute $\rho$ into \eqref{eqn:parameter-pair}. By the general theory of linear $\CC$-groups,
	\begin{align*}
		\rho(\exp X) & = \exp(\mathrm{d}\rho(X)) & & (X \in \mathfrak{g}^\vee), \\
		\mathrm{d} \rho(\Ad(g)X) & = \Ad(\rho(g))\,\mathrm{d}\rho(X) & & (g \in \Lgrp{G}, \; X \in \mathfrak{g}^\vee).
	\end{align*}
	Substitution into \eqref{eqn:parameter-pair} gives
	\begin{align*}
		(\rho\phi)(z) & = z^{\mathrm{d}\rho(\lambda)} \bar{z}^{\Ad(\rho(y)) \mathrm{d}\rho(\lambda)},	\\
		(\rho\phi)(j) & = e^{-\pi i \,\mathrm{d}\rho(\lambda)}\rho(y).
	\end{align*}
	The identities \eqref{eqn:pair-conditions} for $(\rho(y), \mathrm{d}\rho(\lambda))$ in $\Lgrp{H}$ follow from the same properties of $(y, \lambda)$ in $\Lgrp{G}$. Moreover, the differential of a homomorphism between linear algebraic groups preserves semisimplicity of elements in Lie algebras, hence $\mathrm{d}\rho(\lambda)$ is semisimple.
\end{proof}

\begin{theorem}\label{thm:functorial-infchar}
	Let $\phi, \phi'$ be L-parameters for $G$. If $\Oinf(\phi) = \Oinf(\phi')$, then
	\begin{equation*}
		\Oinf(\rho\phi) = \Oinf(\rho\phi').
	\end{equation*}
	In particular, the above equality holds for L-parameters of any two block-equivalent irreducible admissible representations of $G(\R)$, by Corollary \ref{cor:general-necessity}.
\end{theorem}
\begin{proof}
	By assumption, there exist $g, h\in G^\vee$ such that
	\[ \lambda_{\phi'} = \Ad(g)\lambda_\phi, \quad y_{\phi'} = \Ad(h)y_\phi . \]
	Lemma \ref{lem:pair-functoriality} then implies
	\[ \lambda_{\rho\phi'} = \Ad(\rho(g))\lambda_{\rho\phi}, \quad y_{\rho\phi'} = \Ad(\rho(h))y_{\rho\phi}. \]
	These imply $\Oinf(\rho\phi) = \Oinf(\rho\phi')$.
\end{proof}

\begin{corollary}\label{cor:general-block-preservation}
	Assume that for all $\tilde{\pi}, \tilde{\pi}' \in \Pi(H(\R))$ with L-parameters $\tilde{\phi}, \tilde{\phi}'$ respectively, we have
	\begin{equation}\label{eqn:fixed-form-criterion}
		\tilde{\pi} \blocksim \tilde{\pi}' \iff \Oinf(\tilde{\phi}) = \Oinf(\tilde{\phi}').
	\end{equation}
	If $\pi, \pi' \in \Pi(G(\R))$ with L-parameters $\phi, \phi'$ satisfy $\pi \blocksim \pi'$, then $\tilde{\pi} \blocksim \tilde{\pi}'$ holds for all $\tilde{\pi} \in \Pi_{\rho\phi}$ and $\tilde{\pi}' \in \Pi_{\rho\phi'}$.
\end{corollary}
\begin{proof}
	It suffices to combine Theorem \ref{thm:functorial-infchar} with \eqref{eqn:fixed-form-criterion}.
\end{proof}

For an L-parameter $\eta$ for $G$, write $R_\eta \subset \mathbf{X}\left(\mathcal{O}_\eta, \Lgrp{G}\right)$ for its $G^\vee$-orbit; similarly, for an L-parameter $\xi$ for $H$, write $R_\xi \subset \mathbf{X}\left(\mathcal{O}_\xi, \Lgrp{H}\right)$ for its $H^\vee$-orbit. For a semisimple $G^\vee$-conjugacy class $\mathcal O\subset\mathfrak{g}^\vee$, write $\mathcal O_H$ for the $H^\vee$-conjugacy class containing $\mathrm d\rho(\mathcal O)$. Andler's results in \cite{An94} give the following preservation statement for orbit closures.

\begin{proposition}\label{prop:geometric-functoriality}
	The assignment
	\begin{align*}
		\mathbf{X}\left(\rho\right): \mathbf{X}\left(\mathcal{O}, \Lgrp{G}\right) & \to \mathbf{X}\left(\mathcal{O}_H, \Lgrp{H}\right) \\
		(y, F(\lambda)) & \mapsto (\rho(y), F(\mathrm{d}\rho(\lambda)))
	\end{align*}
	is well defined and continuous, where $F(\lambda)$ denotes the canonical flat through $\lambda$ (Section \ref{sec:vogan-infinitesimal-character}). If the L-parameters $\phi$ and $\phi'$ for $G$ have the same classical infinitesimal character $\mathcal{O}$ and satisfy $R_\phi \subset \overline{R_{\phi'}}$, then
	\begin{equation*}
		R_{\rho\phi} \subset \overline{R_{\rho\phi'}}.
	\end{equation*}
\end{proposition}
\begin{proof}
	By reviewing the definition of canonical flats and recalling the fact that $\mathcal{O}$ and $\mathcal{O}_H$ are partitioned by them, we see $(\rho(y), F(\mathrm{d}\rho(\lambda)))$ is independent of the choice of $\lambda$.
	
	Andler \cite[pp.~142--143]{An94} proves that $\mathrm d\rho(F(\lambda))\subset F(\mathrm d\rho(\lambda))$ and the continuity of $\mathbf{X}\left(\rho\right)$. Continuity transports the inclusion $R_\phi\subset\overline{R_{\phi'}}$ to the orbits containing the images, giving the desired inclusion.
\end{proof}

\section{Lifts along representations into \texorpdfstring{$\GL(N,\CC)$}{GL(N,C)}}\label{sec:lifts}
Throughout this section, we fix a nontrivial unitary additive character $\bpsi: \R \to \CC^\times$.

Consider a finite-dimensional algebraic representation of the L-group
\[ \rho: \Lgrp{G} \longrightarrow \GL(N,\CC). \]
Denoting by $\mathrm{pr}: \Lgrp{G} \to \GalR$ the canonical projection, it will be convenient to identify $\rho$ with the L-homomorphism
\begin{align*}
	\Lgrp{G} & \to \GL(N,\CC) \times \GalR, \\
	u & \mapsto (\rho(u),\mathrm{pr}(u))
\end{align*}
in what follows, by abusing notation.

For every $\pi \in \Pi(G(\R))$, let $\phi: \WR \to \Lgrp{G}$ be its L-parameter. The composite $\rho\phi$ corresponds to a unique $\pi_{\rho\phi} \in \Pi(\GL(N,\R))$. We define its \emph{lift} to be
\[ \Lift_\rho(\pi) = \pi_{\rho\phi}. \]
Note that all members of an L-packet for $G$ have the same lift via $\rho$.

For an $N$-dimensional semisimple parameter $\eta:\WR\to\GL(N,\CC)$, we define the Artin $\gamma$-factor by
\[ \gamma(s,\eta,\bpsi) := \epsilon(s,\eta,\bpsi) \frac{L(1-s, \check{\eta})}{L(s,\eta)}, \]
where $\check{\eta}$ denotes the contragredient of $\eta$. The $L(s, \eta)$ (resp.\ $\epsilon(s, \eta, \bpsi)$) here is the Artin L-factor (resp.\ Artin $\epsilon$-factor); they are all viewed as meromorphic functions in $s \in \CC$.

For $\pi \in \Pi_\phi$ and $\rho: \Lgrp{G} \to \GL(N,\CC)$, we define
\begin{equation*}
	\gamma(s, \pi, \rho, \bpsi) := \gamma(s, \rho\phi, \bpsi).
\end{equation*}

\begin{corollary}\label{cor:gamma-block-invariance}
	Given $\rho: \Lgrp{G} \to\GL(N,\CC)$ and $\pi, \pi' \in \Pi(G(\R))$ with L-parameters $\phi, \phi'$ respectively, if $\Oinf(\phi) = \Oinf(\phi')$, then
	\begin{equation}\label{eqn:gamma-block-invariance}
		\gamma(s, \pi, \rho, \bpsi) = \gamma(s, \pi', \rho, \bpsi).
	\end{equation}
	In particular, the equation above holds whenever $\pi \blocksim \pi'$ by Corollary \ref{cor:general-necessity}.
\end{corollary}
\begin{proof}
	For $\sigma \in \Pi(\GL(N,\R))$, we write $\gamma(s, \sigma, \bpsi)$ for its Godement--Jacquet (or standard) $\gamma$-factor. By \cite[Theorem 5.1]{Ja79},
	\begin{equation}\label{eqn:jacquet-artin-comparison}
		\gamma(s, \sigma, \bpsi) = \gamma(s, \phi_\sigma, \bpsi),
	\end{equation}
	where $\phi_\sigma$ is the L-parameter of $\sigma$. Suppose that $\sigma \blocksim \sigma'$; then \cite[(4.4.3)]{Ja79} gives
	\[ \gamma(s, \sigma, \bpsi) = \gamma(s,\sigma',\bpsi). \]

	Now we turn to the given $\pi, \pi'$ and suppose $\Oinf(\phi) = \Oinf(\phi')$. Theorem \ref{thm:functorial-infchar} gives equality of Vogan's infinitesimal characters of $\rho\phi$ and $\rho\phi'$. Theorem \ref{thm:gln-criterion} then gives $\Lift_\rho(\pi) \blocksim \Lift_\rho(\pi')$. The preceding paragraph and \eqref{eqn:jacquet-artin-comparison} show that the Artin $\gamma$-factors of $\rho\phi$ and $\rho\phi'$ coincide. These are precisely the two sides of \eqref{eqn:gamma-block-invariance}.
\end{proof}

Recall that for a parabolic subgroup $P = MU$ of $G$, we have the L-homomorphism $\iota_P: \Lgrp{M} \hookrightarrow \Lgrp{G}$.

\begin{corollary}[Inductivity of local factors]
	\label{cor:parabolic-induction-gamma}
	Let $P = MU$ be a parabolic subgroup of $G$. Let $\sigma \in \Pi(M(\R))$ have L-parameter $\phi_\sigma$. Given $\rho: \Lgrp{G} \to \GL(N,\CC)$,
	\begin{enumerate}[(i)]
		\item every irreducible constituent $\pi$ of $I_{P(\R)}^{G(\R)}(\sigma)$ satisfies
		\begin{equation*}
			\gamma(s, \pi, \rho, \bpsi) = \gamma(s, \rho \iota_P \phi_\sigma, \bpsi) = \gamma(s, \sigma,  \rho\iota_P, \bpsi);
		\end{equation*}
		\item the quotient $L(s, \rho\phi_\pi) / L(s, \rho\iota_P \phi_\sigma)$ is an entire function in $s$.
	\end{enumerate}
\end{corollary}
\begin{proof}
	Fix an irreducible constituent $\pi$ of $I_{P(\R)}^{G(\R)}(\sigma)$, and put $\phi = \iota_P\phi_\sigma$. The orbit inclusion (i) in the proof of Theorem \ref{thm:parabolic-induction-infinitesimal-character} gives $R_\phi\subset\overline{R_{\phi_\pi}}$. Proposition \ref{prop:geometric-functoriality}, applied to $\rho$, gives
	\begin{equation}\label{eqn:parabolic-lifted-orbit-inclusion}
		R_{\rho\phi}\subset\overline{R_{\rho\phi_\pi}}.
	\end{equation}
	
	Since the quasisplit group $\GL(N)$ satisfies the singleton-packet property, Proposition \ref{prop:closure-criterion} implies
	\begin{equation}\label{eqn:parabolic-lifted-bruhat-relation}
		[I(\pi_{\rho\phi}) : \pi_{\rho\phi_\pi}] \neq 0, \quad \text{i.e.}\; \pi_{\rho\phi} \preceq \pi_{\rho\phi_\pi}
	\end{equation}
	by Definition \ref{def:block-equivalence}. By Andler's result on L-divisibility \cite[Théorème 2 (i)]{An94}, applied to \eqref{eqn:parabolic-lifted-bruhat-relation}, with $r$ in \textit{loc.\ cit.} being the standard representation of $\GL(N,\CC)$, we deduce (ii).
	
	On the other hand, Corollary \ref{cor:gamma-block-invariance}, \eqref{eqn:parabolic-lifted-bruhat-relation} together with \cite[(4.4.3)]{Ja79} imply that $\pi_{\rho\phi}$ and $\pi_{\rho \phi_\pi}$ have the same Godement--Jacquet $\gamma$-factor; in turn, \cite[Theorem 5.1]{Ja79} yields the equality between Artin $\gamma$-factors
	\begin{equation}\label{eqn:parabolic-induced-parameter-gamma}
		\gamma(s, \rho\phi_\pi, \bpsi) = \gamma(s, \rho\phi, \bpsi).
	\end{equation}
	The two sides above are $\gamma(s, \pi, \rho, \bpsi)$ and $\gamma(s, \sigma, \rho\iota_P, \bpsi)$, respectively, whence (i).
\end{proof}

\begin{remark}\label{rem:andler-comparison}
	The combination of \cite[Théorème 1]{An94} and \cite[(4.4.3) and Theorem 5.1]{Ja79} also yields exact Artin $\gamma$-factor equality under block equivalence. Corollary \ref{cor:gamma-block-invariance} strengthens this to every fiber of $\Oinf$, and Corollary \ref{cor:parabolic-induction-gamma} gives the equality in the context of parabolic inductions.
\end{remark}

\section{An example}\label{sec:gamma-infinitesimal-character}
We give two irreducible admissible representations of $\SL(3,\R)$ with the same classical Harish-Chandra infinitesimal character and the same central character, but different adjoint $\gamma$-factors. Consider the adjoint representation
\[
	\Ad:\PGL(3,\CC) \to \GL(\mathfrak{sl}_3(\CC)) \simeq \GL(8,\CC),
\]
extended trivially on $\GalR$.

In the notation of Section \ref{sec:gln}, put $\mathbf 1=\chi_{0,0}$ and $\sgn=\chi_{0,1}$. Define the L-parameters $\phi, \phi'$ for $\GL(3)$ corresponding to
\[ \varphi = \sgn \oplus \mathbf{1} \oplus \mathbf{1}, \quad \varphi' = \sgn \oplus \sgn \oplus \sgn. \]
Let $\pi_\phi, \pi_{\phi'} \in \Pi(\GL(3,\R))$ be the corresponding irreducible admissible representations and put
\[ \pi = \pi_\phi|_{\SL(3,\R)}, \quad \pi' = \pi_{\phi'}|_{\SL(3,\R)}. \]
The isomorphism
\[ \SL(3,\R) \times \R^\times \rightiso \GL(3,\R), \quad (g,a) \mapsto ag, \]
shows that $\pi$ and $\pi'$ are irreducible. Moreover, $Z_{\SL(3)}$ is trivial, thus $\pi$ and $\pi'$ both have trivial central character. Both parameters have $\lambda = 0$; thus \cite[Proposition 7.4]{Vo93} gives them the same classical Harish-Chandra infinitesimal character.

Projecting $\phi$ and $\phi'$ to $\PGL(3,\CC)$ gives the L-parameters of $\pi$ and $\pi'$. Direct computation gives
\[ \Ad(\phi) \simeq \mathbf{1}^{\oplus 4} \oplus \sgn^{\oplus 4}, \quad \Ad(\phi') \simeq \mathbf{1}^{\oplus 8} \]
as representations of $\WR$.

Take the additive character $\bpsi: \R \to \CC^\times$ given by $\bpsi(x) = e^{2\pi i x}$, and set $\Gamma_\R(z) = \pi^{-z/2} \Gamma(z/2)$. The Archimedean L-factor formulas \cite[(3.6)]{Kn94} give
\[ L(s,\pi,\Ad) = \Gamma_\R(s)^4 \Gamma_\R(s+1)^4, \quad L(s,\pi',\Ad)=\Gamma_\R(s)^8. \]

Both adjoint parameters are self-dual. The additive character $\bpsi$ is the one in \cite[(1.5)]{Kn94}, and the $\epsilon$-factor formulas \cite[(3.7)]{Kn94} give
\[ \epsilon(s, \mathbf{1}, \bpsi) = 1, \quad \epsilon(s, \sgn, \bpsi) = i. \]
Both adjoint $\epsilon$-factors thus equal $1$. The definition of the $\gamma$-factor in Section \ref{sec:lifts} then gives
\begin{align*}
	\gamma(s, \pi, \Ad, \bpsi) & = \frac{\Gamma_\R(1-s)^4\Gamma_\R(2-s)^4}{\Gamma_\R(s)^4\Gamma_\R(s+1)^4}, \\
	\gamma(s, \pi', \Ad, \bpsi) & = \frac{\Gamma_\R(1-s)^8}{\Gamma_\R(s)^8}.
\end{align*}
It is then routine to deduce that
\[ \operatorname{ord}_{s=0} \gamma(s, \pi, \Ad, \bpsi) = 4, 	\quad \operatorname{ord}_{s=0}\gamma(s, \pi', \Ad, \bpsi) = 8. \]
Thus the two adjoint $\gamma$-factors differ although the classical infinitesimal and central characters agree.

The distinction is visible through Definition \ref{def:vogan-infinitesimal-character}. For the two L-parameters for $\SL(3)$, we have $\lambda_{\phi} = 0 = \lambda_{\phi'}$, whereas
\[ y_\phi = \operatorname{diag}(-1,1,1) \CC^{\times}, \quad y_{\phi'} = \operatorname{diag}(-1,-1,-1) \CC^{\times} \]
in $\PGL(3,\CC)$; here we omitted the coordinates in $\GalR$ from the notation. Note that $y_{\phi'}$ is central in $\PGL(3,\CC)$ and $y_\phi$ is not, thus $Y_\phi \neq Y_{\phi'}$. Consequently, the original representations of $\GL(3,\R)$ have equal classical infinitesimal character but lie in different blocks by Corollary \ref{cor:general-necessity}.

% --- Bibliography: biblatex, database in RealGamma.bib ---------------------
\printbibliography[heading=bibintoc]

\vspace{1em}
\begin{flushleft} \small
	W.-W. Li: Beijing International Center for Mathematical Research / School of Mathematical Sciences, Peking University. No.\ 5 Yiheyuan Road, 100871 Beijing, People's Republic of China. \\
	E-mail address: \href{mailto:wwli@bicmr.pku.edu.cn}{\texttt{wwli@bicmr.pku.edu.cn}}
\end{flushleft}

\end{document}